\documentclass[12pt]{article}
\usepackage{amsmath,amssymb,amsthm,lmodern}
\usepackage{geometry}
\usepackage{hyperref}
\hypersetup{colorlinks=true,linkcolor=blue,filecolor=blue,urlcolor=blue,
 citecolor=blue,bookmarksnumbered=true,pdfauthor={Ye Zhang},
 pdftitle={On three problems of Garofalo and Vassilev in Heisenberg-type groups}}

\def\R{\mathbb R}
\def\C{\mathbb C}
\def\G{\mathbb G}
\def\H{\mathbb H}
\def\X{X}

\def\I{\mathbb I}

\def\grad{\nabla_{\!H}}
\def\D{\Delta_H}
\def\Dp{\Delta_{H,p}}
\newtheorem{problem}{Problem}
\newtheorem{theo}{Theorem}[section]
\newtheorem{lemma}[theo]{Lemma}
\newtheorem{example}[theo]{Example}
\newtheorem{remark}[theo]{Remark}
\numberwithin{equation}{section}
\title{On three problems of Garofalo and Vassilev in Heisenberg-type groups}
\author{Sheng-Chen Mao \and Ye Zhang}
\date{}

\begin{document}
\maketitle
\vspace{-1.0cm}
\bigskip

\medskip

{\bf Abstract.} In this work, we give negative answers to Problems 1, 3 and 4 raised by Garofalo and Vassilev \cite{GV24} concerning the characterization of gauge balls in Heisenberg-type groups. More precisely, for $p=2$, we construct a family of smooth bounded domains for which the interior and exterior overdetermined problems admit explicit solutions. Already in $\H^2$, these domains give counterexamples to the problems of Garofalo and Vassilev. Moreover, both pointwise identities proposed by Garofalo and Vassilev hold in our examples. 

\medskip


\medskip


\section{Introduction}

Let $D$ be a smooth bounded domain in $\R^d$. It is well known that if $D$ is a ball of radius $R$ centered at the origin, then the solution of
\[
 -\Delta u=1\quad\mbox{in $D$},\qquad u=0\quad\mbox{on $\partial D$}
\]
is given by $u(y)=(R^2-|y|^2)/(2d)$. In particular, its exterior normal derivative is constant on $\partial D$. The celebrated symmetry result of Serrin \cite{S71} asserts that this additional boundary condition characterizes balls. Serrin's proof is based on the method of moving planes. For an alternative proof, we refer to Weinberger \cite{W71}. 

The analogous problem for the $p$-Laplacian was studied, among others, by Garofalo and Lewis \cite{GL89}. There is also an exterior counterpart: for $1<p<d$, let $v$ be the $p$-capacitary potential of $D$, i.e., $v$ is $p$-harmonic in $\R^d\setminus\overline D$, equals one on $\partial D$ and vanishes at infinity; then the fact that $|\nabla v|$ is constant on $\partial D$ implies that $D$ is a ball. See for example \cite{P19} and the references therein. For earlier results under additional assumptions, we refer to \cite{GS99, R96}.

In \cite{GV24}, Garofalo and Vassilev formulated four problems of this nature in the setting of Heisenberg-type groups. In this paper we will show that, even in $\H^2$, neither the interior nor the exterior overdetermined boundary conditions determines a gauge ball. Thus we give negative answers to Problems 1, 3 and 4 there.

\subsection{Heisenberg-type groups}

Let us first recall some notation. We identify a Heisenberg-type group $\G$ with $\R^n\times\R^m$ via the (group) exponential map. The group law is given by
\[
 (x,t)\cdot(x',t')=\left(x+x',t+t'+\frac12[x,x']\right),
\]
where for any $\lambda\in\R^m$ the skew-symmetric $n \times n$ matrix $J_\lambda$ defined by
\[
 \langle J_\lambda x,x'\rangle=\langle\lambda,[x,x']\rangle
 \quad\mbox{satisfies}\quad J_\lambda^2=-|\lambda|^2\I_n.
\]
Let $\X_1,\ldots,\X_n$ be the left-invariant vector fields associated with the canonical basis of the first layer. Recall that
\begin{equation}\label{grad}
 \grad u:=(\X_1u,\ldots,\X_nu)=\nabla_xu+\frac12 J_{\nabla_tu}x,\qquad
 \Dp u:=\sum_{j=1}^n\X_j\big(|\grad u|^{p-2}\X_ju\big).
\end{equation}
In particular, $\Delta_{H,2}$ is the sub-Laplacian $\D=\sum_{j=1}^n\X_j^2$. We denote by $dg=dx\,dt$ the Haar measure on $\G$ and by $Q=n+2m$ its homogeneous dimension.

The Kor\'anyi--Kaplan gauge and the associated balls centered at the identity are given respectively by
\[
 N(x,t) :=(|x|^4+16|t|^2)^{\frac14},\qquad
 B_R:=\{(x,t)\in\G:N(x,t)<R\}.
\]
We call a set gauge ball if it is a left-translation of $B_R$ for some $R > 0$.  
Recall that a fundamental solution of $-\D$ with pole at the identity is a positive constant multiple of $N^{2-Q}$, cf.\ \cite{F73, K80, BLU07}. Moreover, a direct calculation gives
\begin{equation}\label{gaugegrad}
 |\grad N(x,t)|=\frac{|x|}{N(x,t)},\qquad (x,t)\ne(0,0).
\end{equation}
Consequently, if $u=\varphi(N)$, then $|\grad u|=|\varphi'(R)|\,|x|/R$ on $\partial B_R$. This explains the occurrence of $|x|$ in the two overdetermined conditions below, as well as the restriction on the left-translations along the center (which keeps $|x|$ unchanged).

\subsection{The four problems of Garofalo and Vassilev}

For the convenience of the reader, we recall the four problems in \cite{GV24}, keeping their numbering and using our notation. Moreover, since our examples given below are smooth functions, there is no need to consider the weak solutions and everything below can be interpreted as classical solutions. For details about the weak solutions as well as the sense of the boundary condition, we refer to \cite{GV24}.

\medskip
\noindent{\bf The interior problems.} Let $\Omega$ be a bounded domain in $\G$ and $1<p<+\infty$. Consider the nonnegative solution of the following equation.
\begin{equation}\label{int}
 -\Dp f=|x|^p\quad\mbox{in $\Omega$},\qquad f=0\quad\mbox{on $\partial\Omega$}.
\end{equation}

\begin{problem}\label{P1}
Suppose that, for some constant $c_1\geq0$, the solution of \eqref{int} satisfies
\begin{equation}\label{inbc}
 |\grad f|=c_1|x|\quad\mbox{on $\partial\Omega$}.
\end{equation}
Is it true that (up to a left-translation along the center) $\Omega$ coincides with $B_R$ for some $R > 0$?
\end{problem}

\begin{problem}\label{P2}
Assume that $\Omega$ is smooth and that $f$ satisfies \eqref{int} and \eqref{inbc}. Is it true that
\begin{equation}\label{inP}
 |\grad f|^p+\frac{2p}{(p-1)(Q+p)}|x|^pf
 =c_1^p|x|^p,\qquad \forall\,(x,t)\in\Omega?
\end{equation}
\end{problem}

Of course when $\Omega=B_R$, the solution of \eqref{int} and \eqref{inbc} satisfies the properties stated in Problems \ref{P1} and \ref{P2}. See for example \cite[Proposition~1.1]{GV24}.

\medskip
\noindent{\bf The exterior problems.} Let $1<p<Q$ and  $E=\G\setminus\overline\Omega$. The $p$-capacitary problem of $\Omega$ is to find the solution of
\begin{equation}\label{ext}
 \Dp v=0\quad\mbox{in $E$},\qquad v=1\quad\mbox{on $\partial\Omega$},\qquad
 \lim_{N(g)\to+\infty}v(g)=0 .
\end{equation}

\begin{problem}\label{P3}
Let $\Omega$ be a connected open set and suppose that the solution of \eqref{ext} satisfies
\begin{equation}\label{outbc}
 |\grad v|=c_2|x|\quad\mbox{on $\partial\Omega$}
\end{equation}
for some constant $c_2>0$. Is it true that (up to a left-translation along the center) $\Omega$ coincides with $B_R$ for some $R > 0$?
\end{problem}

\begin{problem}\label{P4}
Assume $v$ is a solution of \eqref{ext} and there is $c_3>0$ such that
\begin{equation}\label{outP}
\frac{|\grad v|^p}{v^{\frac{p(Q+p-2)}{Q-p}}}
 =c_3^p|x|^p,\qquad \forall\,(x,t)\in E.
\end{equation}
Is it true that $\Omega$ is a gauge ball?
\end{problem}

Again for $\Omega=B_R$, the solution of \eqref{ext} satisfies the properties stated in Problems \ref{P3} and \ref{P4} (cf.\ \cite[(1.40)]{GV24}).

\medskip

Under assumptions on both the group and the domain, Garofalo and Vassilev obtained affirmative answers to the above problems for bounded domains, cf.\ \cite[Theorems~1.7 and 1.10, Proposition~1.8 and the discussion following Problem~4]{GV24}. There are also some counterparts of such results in the literature. See for example \cite{MT23, DGGSV26}. 

\subsection{Main results}

In the sequel we restrict ourselves to the case $p=2$. A direct calculation gives
\begin{equation}\label{system22}
 \D N^4=4(Q+2)|x|^2,\qquad |\grad N^4|^2=16|x|^2 N^4 .
\end{equation}
The main idea of the proof is that one can add a nonconstant polynomial of degree two to $N^4$ while keeping both equalities in \eqref{system22}. Let us first give a simple example.
\begin{example}\label{H2}
Let $\G=\H^2\cong\C^2\times\R$ (a special Heisenberg-type group with $J_\lambda x=i\lambda x$). Writing $x=(x_1,x_2)$, set
\begin{equation}\label{explicit}
 W=(|x_1|^2+|x_2|^2-1)^2+4|x_2|^2+16t^2,\qquad \Omega=\{W<2\}.
\end{equation}
Then $\Omega$ is a bounded connected open set with $C^\infty$ boundary containing the identity. Furthermore, it is different from any gauge ball. The functions
\[
 f=\frac{2-W}{32}\quad\mbox{in $\Omega$},\qquad v=\frac{2}{W}\quad\mbox{in $E$}
\]
solve \eqref{int} and \eqref{ext}, respectively. They satisfy both the boundary conditions \eqref{inbc}, \eqref{outbc} and the pointwise identities \eqref{inP}, \eqref{outP} with $c_1=\sqrt{2}/8$ and $c_2=2\sqrt{2}$.
\end{example}

In particular, the domain $\Omega$ gives negative answers to Problems~\ref{P1}, \ref{P3} and \ref{P4} of \cite{GV24}. Moreover, we can prove a much stronger generalization of Example \ref{H2} under mild assumptions, which will be discussed in Section~\ref{cliff}.

\begin{theo}\label{main}
Suppose that the first layer admits an orthogonal decomposition $V_+\oplus V_-$ with
\[
 \dim V_+=\dim V_-,\qquad J_\lambda V_\pm\subset V_\pm,\quad
 \forall\,\lambda\in\R^m .
\]
Write $x=x_++x_-$ with $x_\pm \in V_\pm$. For $b>0$ and $A> b^2$, set
\begin{equation}\label{W}
 W(x,t)=|x|^4+16|t|^2-2b\big(|x_+|^2-|x_-|^2\big)+b^2,\qquad
 \Omega=\{W<A\}.
\end{equation}
Then $\Omega$ is a bounded connected open set with $C^\infty$ boundary containing the identity, different from any gauge ball. Moreover, the functions
\begin{equation}\label{fv}
 f=\frac{A-W}{4(Q+2)}\quad\mbox{in $\Omega$},\qquad
 v=\left(\frac{A}{W}\right)^{\frac{Q-2}{4}}\quad\mbox{in $E$}
\end{equation}
solve \eqref{int} and \eqref{ext}, respectively, and satisfy \eqref{inbc} and \eqref{outbc} with
\begin{equation}\label{constants}
 c_1=\frac{\sqrt A}{Q+2},\qquad c_2=\frac{Q-2}{\sqrt A}.
\end{equation}
Furthermore,
\begin{align}
 |\grad f|^2+\frac{4}{Q+2}|x|^2f&=c_1^2|x|^2
       &&\mbox{in $\Omega$},\label{inner}\\
 \frac{|\grad v|^2}{v^{\frac{2Q}{Q-2}}}&=c_2^2|x|^2
       &&\mbox{in $E$}.\label{outer}
\end{align}
\end{theo}

\begin{remark}
Notice the difference between Problems~\ref{P2} and \ref{P4}. In Problem~\ref{P2} the pointwise identity is the desired conclusion. In Problem~\ref{P4} it is the assumption from which one wishes to deduce the shape of the domain. So at this moment by our construction we still do not have a counterexample to Problem~\ref{P2}. 
\end{remark}

In Section~\ref{cliff} we give characterizations of the assumption of Theorem~\ref{main} in terms of Clifford modules, and then we prove the theorem in Section~\ref{proof}.

\section{Characterizations of the assumption in Theorem \ref{main}}\label{cliff}

Let $V=\R^n$ denote the first layer of $\G$.  Recall that $J_\lambda^2=-|\lambda|^2\I_n$. By polarization, we have
\[
 J_\lambda J_\mu+J_\mu J_\lambda
 =-2\langle\lambda,\mu\rangle\I_n,\qquad
 \forall\,\lambda,\mu\in\R^m .
\]
It follows from the universal property (cf.\ \cite[CHAPTER I, Proposition 1.1]{LM89}) of the Clifford algebra that $V$ is a $\mathrm{Cl}_{m,0}$-module with Clifford multiplication $\lambda\cdot x=J_\lambda x$. In particular, a subspace of $V$ is a Clifford submodule if and only if it is invariant under all the $J_\lambda$.

Let $d_m$ denote the real dimension of an irreducible
$\mathrm{Cl}_{m,0}$-module. By the classification of real Clifford
algebras (cf.\ \cite[CHAPTER I, Theorem 5.8]{LM89}), we have $d_{m+8}=16d_m$ and
\begin{equation}\label{dimtable}
 \begin{array}{c|rrrrrrrr}
 m&1&2&3&4&5&6&7&8\\ \hline
 d_m&2&4&4&8&8&8&8&16
 \end{array}\,.
\end{equation}
For $m\equiv3,7\pmod 8$ there are two inequivalent irreducible modules,
both of dimension $d_m$. In all other cases there is only one up to
equivalence.

\begin{lemma}\label{split}
The following conditions are equivalent.
\begin{itemize}
 \item[(i)] $V$ admits the orthogonal decomposition in Theorem~\ref{main}.
 \item[(ii)] There exists a self-adjoint involution $S$ of $V$ which
 is a $\mathrm{Cl}_{m,0}$-module endomorphism and has trace zero, i.e.,
 \begin{equation}\label{conditions}
  S^*=S,\qquad S^2=\I_n,\qquad \mathrm{tr}\,S=0,\qquad
  SJ_\lambda=J_\lambda S,\quad\forall\,\lambda\in\R^m .
 \end{equation}
 \item[(iii)] The total number of irreducible summands of $V$,
 counted with multiplicity, is even, i.e., $2d_m\mid n$.
\end{itemize}
\end{lemma}

\begin{proof}
(i) $\Rightarrow$ (ii).  Suppose that (i) holds. It suffices to set $S(x_++x_-)=x_+-x_-$. We can check directly that \eqref{conditions} holds. (ii) $\Rightarrow$ (i). If $S$ satisfies \eqref{conditions}, then
$V_\pm=\ker(S\mp\I_n)$ are orthogonal Clifford submodules. Moreover,
$\dim V_+-\dim V_-=\mathrm{tr}\,S=0$. 

(i) $\Rightarrow$ (iii).
Under the assumption of (i), $V_+$ is a submodule and thus is a finite orthogonal direct sum of irreducible
submodules, which implies $d_m\mid n/2$.
(iii) $\Rightarrow$ (i).
$V$ can be written as an orthogonal direct sum of $n/d_m$ irreducible
submodules. If $2d_m\mid n$, we take the direct
sum of any $n/(2d_m)$ of the above summands as $V_+$ and take 
the direct
sum of the rest $n/(2d_m)$ of the summands as $V_-$.
\end{proof}

\begin{remark}
(i) For the Heisenberg group $\H^k$, we have $\mathrm{Cl}_{1,0}\simeq\C$
and $V=\C^k$. Thus the Clifford submodules are precisely the complex
subspaces of $\C^k$. In particular, the assumption in
Theorem~\ref{main} holds if and only if $k$ is even.

(ii) For $m\equiv3,7\pmod 8$, $V_+$ and $V_-$ need not be equivalent 
Clifford modules.
\end{remark}

\section{Proof of Theorem \ref{main}}\label{proof}
We first prove the identity
\begin{equation}\label{system}
 \D W=4(Q+2)|x|^2,\qquad |\grad W|^2=16|x|^2W .
\end{equation}
To this end, let $S$ be the endomorphism in Lemma~\ref{split} corresponding to the given decomposition and set
\[
 q(x)=\langle Sx,x\rangle=|x_+|^2-|x_-|^2 .
\]
Now we can write $W=N^4-2bq+b^2$. Observing that by \eqref{conditions}, we get
\[
 \D q=2\,{\rm tr}\,S=0. 
\]
Combining this with the first equation of \eqref{system22}, we obtain the first equation of \eqref{system}. On the other hand,
\begin{align*}
 \frac1{16}|\grad W|^2
 &=\big|\,|x|^2x-bSx+4J_t x\big|^2\\
 &=|x|^6-2b|x|^2q(x)+b^2|x|^2+16|t|^2|x|^2=|x|^2 W,
\end{align*}
where in the second equality we have used the fact that $|Sx|=|x|$ and that $J_t x$ is orthogonal to both $x$ and $Sx$. So we proved the second equation of \eqref{system}. As a consequence, we obtain that
\[
 -\D f=|x|^2,\qquad |\grad f|^2=\frac{|x|^2W}{(Q+2)^2} \qquad 
     \mbox{in $\Omega$}
\]
and 
\[
 |\grad f|^2+\frac{4}{Q+2}|x|^2 f
 =\frac{|x|^2}{(Q+2)^2}\big(W+(A-W)\big)=\frac{A|x|^2}{(Q+2)^2}.
\]
To prove the equations for $v$, we notice that for any $\gamma\in\R$ we have
\[
 \D W^\gamma=4\gamma(Q-2+4\gamma)|x|^2 W^{\gamma-1}
 \quad\mbox{on $\{W>0\}$}.
\]
Taking $\gamma=(2-Q)/4$ yields $\D v=0$ in $E$. Moreover \eqref{fv} and \eqref{system} imply that
\begin{align*}
 |\grad v|^2=(Q-2)^2\frac{|x|^2}{W}\,v^2
       =\frac{(Q-2)^2}{A}|x|^2v^{\frac{2Q}{Q-2}} \qquad
     \mbox{in $E$}.
\end{align*}
Since $W=A$ on $\partial\Omega$, we obtain on the boundary that $f=0$, $v=1$ and the gradient conditions \eqref{inbc} and \eqref{outbc} with the constants in \eqref{constants}.

We next show that $\Omega$ has the required geometric properties. For this purpose, it is convenient to rewrite \eqref{W} as
\begin{equation}\label{geom}
 W=(|x|^2-b)^2+4b|x_-|^2+16|t|^2 .
\end{equation}
Clearly $\Omega$ is bounded and nonempty. The only possible critical values of $W$ are $0$ and $b^2$, which can be easily seen from
\[
 \nabla_x W=4\big((|x|^2-b)x_++(|x|^2+b)x_-\big),\qquad \nabla_t W=32t .
\]
Hence $\partial\Omega=\{W=A\}$ is smooth. To see the connectedness, we first move $t$ to $0$ and then replace $x_-$ by $s x_-$ with $s$ decreasing from $1$ to $0$. Along the latter path $W$ is nonincreasing, since
\[
 \frac{d}{ds} W(x_++s x_-,0)=4s|x_-|^2\big(|x_+|^2+s^2|x_-|^2+b\big)\ge0 .
\]
It remains to notice that $\{x_+\in V_+:(|x_+|^2-b)^2<A\}$ is connected, since $\dim V_+\ge d_m\ge 2$ by \cite[CHAPTER I, Theorem 5.8]{LM89}. Also $E=\{W>A\}$ is connected. In fact, keeping $x$ fixed, we can move any point of $E$ to infinity by increasing $|t|$, and $E$ contains the complement of a large Euclidean ball.

The projection of a gauge ball onto the first layer is a Euclidean ball. However, the projection of $\Omega$ is symmetric with respect to the origin and its sections in $V_+$ and $V_-$ are determined, respectively, by
\[
 (|x_+|^2-b)^2<A,\qquad (|x_-|^2+b)^2<A.
\]
Since $b > 0$, the two sections are balls of different radii. Since a Euclidean ball symmetric about the origin is centered there, it is not possible for $\Omega$ to be a gauge ball.
\hfill$\square$

\medskip

\paragraph*{Acknowledgements.}

S.-C. Mao is supported by the China Postdoctoral Science
Foundation (Grant No.~2026M793367). Y. Zhang has received funding from
the European Research Council under the European Union's Horizon 2020
research and innovation programme (grant agreement GEOSUB, No.~945655).

\paragraph*{Declaration of AI Use.}

During the preparation of this manuscript, OpenAI's ChatGPT was used in exploring possible approaches, generating preliminary research ideas, and preparing and revising the manuscript. All mathematical results, arguments, and proofs presented in the manuscript were independently checked and verified by the authors. The authors take full responsibility for the content of the manuscript.

\medskip
\mbox{}\\
Sheng-Chen Mao\\
School of Mathematics and Statistics \\
Lanzhou University \\
No. 222 Tianshui South Road \\
Lanzhou 730000, P.R. China \\
\noindent
\begin{tabular}{@{}ll@{}}
{E-Mails:}&{\ttfamily maoshengchen@lzu.edu.cn; maosci@163.com }
\end{tabular}
 
\bigskip\noindent
Ye Zhang  (\textit{Corresponding author}) \\
SISSA  \\
via Bonomea, 265 \\
34136 Trieste, Italy \\
\noindent
\begin{tabular}{@{}ll@{}}
{E-Mails:}&{\ttfamily yezhang@sissa.it; zhangye0217@gmail.com }
\end{tabular}

\begin{thebibliography}{10}

\bibitem{BLU07}
A.~Bonfiglioli, E.~Lanconelli, and F.~Uguzzoni.
\newblock {\em Stratified {L}ie groups and potential theory for their
  sub-{L}aplacians}.
\newblock Springer Monographs in Mathematics. Springer, Berlin, 2007.

\bibitem{DGGSV26}
F.~Dragoni, N.~Garofalo, G.~Giovannardi, P.~Salani, and D.~Vassilev.
\newblock Exterior $ p $-capacitary rigidity on groups of heisenberg type.
\newblock {\em arXiv preprint arXiv:2611.31493}, 2026.

\bibitem{F73}
G.~B. Folland.
\newblock A fundamental solution for a subelliptic operator.
\newblock {\em Bull. Amer. Math. Soc.}, 79:373--376, 1973.

\bibitem{GL89}
N.~Garofalo and J.~L. Lewis.
\newblock A symmetry result related to some overdetermined boundary value
  problems.
\newblock {\em Amer. J. Math.}, 111(1):9--33, 1989.

\bibitem{GS99}
N.~Garofalo and E.~Sartori.
\newblock Symmetry in exterior boundary value problems for quasilinear elliptic
  equations via blow-up and a priori estimates.
\newblock {\em Adv. Differential Equations}, 4(2):137--161, 1999.

\bibitem{GV24}
N.~Garofalo and D.~Vassilev.
\newblock Overdetermined problems in groups of {H}eisenberg type: conjectures
  and partial results.
\newblock {\em J. Funct. Anal.}, 287(10):Paper No. 110588, 46, 2024.

\bibitem{K80}
A.~Kaplan.
\newblock Fundamental solutions for a class of hypoelliptic {PDE} generated by
  composition of quadratic forms.
\newblock {\em Trans. Amer. Math. Soc.}, 258(1):147--153, 1980.

\bibitem{LM89}
H.~B. Lawson, Jr. and M.-L. Michelsohn.
\newblock {\em Spin geometry}, volume~38 of {\em Princeton Mathematical
  Series}.
\newblock Princeton University Press, Princeton, NJ, 1989.

\bibitem{MT23}
V.~Martino and G.~Tralli.
\newblock Overdetermined problems for gauge balls in the heisenberg group.
\newblock {\em arXiv preprint arXiv:2310.10389}, 2023.

\bibitem{P19}
G.~Poggesi.
\newblock Radial symmetry for {$p$}-harmonic functions in exterior and
  punctured domains.
\newblock {\em Appl. Anal.}, 98(10):1785--1798, 2019.

\bibitem{R96}
W.~Reichel.
\newblock Radial symmetry for an electrostatic, a capillarity and some fully
  nonlinear overdetermined problems on exterior domains.
\newblock {\em Z. Anal. Anwendungen}, 15(3):619--635, 1996.

\bibitem{S71}
J.~Serrin.
\newblock A symmetry problem in potential theory.
\newblock {\em Arch. Rational Mech. Anal.}, 43:304--318, 1971.

\bibitem{W71}
H.~F. Weinberger.
\newblock Remark on the preceding paper of {S}errin.
\newblock {\em Arch. Rational Mech. Anal.}, 43:319--320, 1971.

\end{thebibliography}
\end{document}